\documentclass[11pt]{article}

\usepackage[T1]{fontenc}
\usepackage{lmodern}
\usepackage{amsmath,amssymb,amsthm}
\usepackage[margin=1in]{geometry}
\usepackage{enumitem}
\usepackage{xcolor}
\usepackage[colorlinks=true,linkcolor=blue!45!black,citecolor=blue!45!black,urlcolor=blue!45!black]{hyperref}
\usepackage{microtype}

\newtheorem{theorem}{Theorem}[section]
\newtheorem{lemma}[theorem]{Lemma}

\newtheorem{corollary}[theorem]{Corollary}
\theoremstyle{definition}
\newtheorem{definition}[theorem]{Definition}
\newtheorem{example}[theorem]{Example}

\numberwithin{equation}{section}

\newcommand{\Z}{\mathbb Z}
\newcommand{\N}{\mathbb N}
\newcommand{\Cl}{\operatorname{Cl}}
\newcommand{\SL}{\operatorname{SL}}
\newcommand{\ab}{\pi_{\mathrm{ab}}}
\newcommand{\D}{\mathcal D}
\newcommand{\core}{\mathcal C}

\newcommand{\ip}[2]{\langle #1,#2\rangle}
\newcommand{\mat}[4]{\begin{pmatrix}#1&#2\\#3&#4\end{pmatrix}}

\title{The core recognizes the normal subgroups\\ of Thompson's group \(F\)}
\author{Gili Golan}
\date{}

\begin{document}
\maketitle

\begin{abstract}
The core of a subgroup \(H\) of Thompson's group \(F\) is an analogue
of the Stallings core of a subgroup of a free group.  Unlike the
Stallings core, the core of \(H\) accepts more than \(H\): it accepts
all the piecewise-\(H\) functions in \(F\).  These functions form the closure
of \(H\), which can be much larger than \(H\).  We prove that the core
of \(H\) nevertheless determines whether \(H\) contains the derived
subgroup of \(F\), or equivalently, whether \(H\) is a nontrivial
normal subgroup of \(F\).  Namely, \(H\) contains the derived subgroup of
\(F\) if and only if the closure of \(H\) does; equivalently, if and
only if the core of \(H\) has a unique middle vertex and this vertex
has two outgoing edges.  This answers a question which arose in the
solution of the generation problem in \(F\), and yields a simple
solution of the generation problem in every finitely generated normal
subgroup of \(F\).  It also implies that every weakly maximal subgroup
of \(F\) which is not normal in \(F\) is closed.
\end{abstract}

\section{Introduction}
\label{sec:introduction}

Thompson's group \(F\) is the group of all increasing piecewise linear
homeomorphisms of the interval \([0,1]\) with finitely many
breakpoints, where all breakpoints are dyadic fractions and all slopes
are integer powers of \(2\).  A useful tool in the study of
subgroups of \(F\) is the core.  Recall that a finitely generated
subgroup of a free group can be described by a finite automaton, its
Stallings core \cite{St}, which accepts exactly the elements of the
subgroup.  An analogue of the Stallings core for subgroups of \(F\)
(and more generally, for subgroups of diagram groups) was defined by
Guba and Sapir and first appeared in print in \cite{GS}; see
Section~\ref{sec:core} for its description in terms of tree diagrams.  The \emph{core} of a subgroup
\(H\) of \(F\) is an automaton associated with \(H\), which is finite
if \(H\) is finitely generated.

Unlike the Stallings core of a subgroup of a free group, the core of
\(H\) can accept functions which do not belong to \(H\).  A function is
a \emph{piecewise-\(H\) function} if there is a finite subdivision of
\([0,1]\) such that on each interval of the subdivision it coincides
with a function in \(H\).  The functions in \(F\) which are accepted
by the core of \(H\) are exactly the piecewise-\(H\) functions in \(F\)
\cite[Theorem~5.6]{generation}.  They form a subgroup of \(F\), the
\emph{closure} of \(H\), denoted \(\Cl(H)\).  The subgroup \(H\) is
\emph{closed} if \(H=\Cl(H)\).  The closure of \(H\) can be much larger
than \(H\).  For example, there is an elementary amenable subgroup of
\(F\) whose closure contains a copy of \(F\)
\cite[Section~11]{generation}, and there are proper subgroups of
infinite index in \(F\) whose closure is \(F\) (see
Section~\ref{sec:relative}).

Nevertheless, the core and the closure play an important role in the
study of subgroups of \(F\).  If \(H\) is finitely generated, then the
core of \(H\) is finite, and hence the membership problem in \(\Cl(H)\)
is decidable.  Every maximal subgroup of infinite index in \(F\) is
closed \cite{maximal}, and most of the known examples of such subgroups
were constructed by means of the core \cite{GS,generation,AN,maximal}.
Finitely generated closed subgroups of \(F\) are undistorted in \(F\)
\cite{GPSclosed}, and every finitely generated maximal subgroup of
\(F\) is of type \(F_\infty\) \cite{finiteness}.  The closure is also
used in the proof that every subgroup of \(F\) which is isomorphic to
\(F\) is undistorted \cite{undistorted}.

The core of \(H\) is also the core of \(\Cl(H)\) \cite{generation}.
Hence the core cannot distinguish between \(H\) and \(\Cl(H)\).  In
particular, if a property of \(H\) is determined by the core of \(H\),
then \(H\) has this property if and only if \(\Cl(H)\) has it.
Solvability is such a property: \(H\) is solvable if and only if
\(\Cl(H)\) is solvable, and there is an algorithm which, given a finite
core of \(H\), decides whether \(H\) is solvable
\cite[Section~11]{generation}.  In this paper we prove that the core of
\(H\) also determines whether \(H\) contains the derived subgroup of
\(F\).  The question arose in the solution of the \emph{generation
problem} in \(F\) \cite{generation}; that is, the problem of deciding
whether a given finite subset \(X\) of \(F\) generates \(F\).  Let
\(F'\) be the derived subgroup of \(F\), and recall that \(F/F'\) is
isomorphic to \(\Z^2\).  Let \(H\) be the subgroup generated by \(X\).
As in any group, \(H=F\) if and only if \(F'\leq H\) and \(HF'=F\).
The condition \(HF'=F\) says that the image of \(X\) in \(F/F'\)
generates \(F/F'\), and it is easy to verify.  Hence one has to decide
whether \(H\) contains \(F'\).  For that, the following criterion was
proved in \cite{generation}.

\begin{theorem}[{\cite[Theorem~7.16]{generation}}]\label{thm:criterion}
Let \(H\) be a subgroup of \(F\).  Then \(H\) contains \(F'\) if and
only if the following two conditions hold.
\begin{enumerate}[label=\textup{(\arabic*)}]
\item The closure of \(H\) contains \(F'\).
\item There is a function in \(H\) which fixes a dyadic fraction
  \(c\in(0,1)\) and has slope \(1\) on the left of \(c\) and slope
  \(2\) on the right of \(c\).
\end{enumerate}
\end{theorem}

If \(H\) is finitely generated, then Condition~(1) is easy to verify:
it holds if and only if the core of \(H\) has a unique middle vertex
and this vertex has two outgoing edges (see
Section~\ref{sec:generation}).
Condition~(2) is of a different nature, and the algorithm given in
\cite[Section~8]{generation} for verifying it is much more involved.
It was asked in \cite[Problem~12.1]{generation} whether Condition~(2)
is in fact superfluous.  In \cite{maximal} this was proved in the case
where the image of \(H\) in \(\Z^2\) is of the form \(p\Z\times q\Z\),
and in particular in the case where \(H\) maps onto the abelianization
of \(F\).  Thus the core of \(H\) and the image of \(H\) in \(\Z^2\)
determine whether \(H=F\).  In this paper we prove that Condition~(2)
is always superfluous.

\begin{theorem}\label{thm:main}
Let \(H\) be a subgroup of Thompson's group \(F\).  Then \(H\) contains
the derived subgroup of \(F\) if and only if the closure of \(H\)
contains the derived subgroup of \(F\).
\end{theorem}

Thus, if every function in \(F'\) is a piecewise-\(H\) function, then
every function in \(F'\) belongs to \(H\).  Since the nontrivial normal
subgroups of \(F\) are exactly the subgroups which contain \(F'\) (see
Section~\ref{sec:derived}), the core of \(H\) determines whether \(H\)
is normal in \(F\).

The proof in \cite{maximal} relies heavily on the assumption on the
image of \(H\) in \(\Z^2\), and it does not extend to the general case.
In Section~\ref{sec:main} we reduce Theorem~\ref{thm:main} to a
statement about two finite binary trees with the same number of
leaves.  In Section~\ref{sec:trees} we prove this statement.  To do
so, we label the vertices of the two trees by generators of a certain
group, so that the label of every vertex is the product of the labels
of its two children.  The labels of the leaves then force this group to
be trivial, and the statement follows from a criterion of McDermott
\cite{McD} for the triviality of groups of Fibonacci type.  We also
give a short direct proof of the case we need.

Theorem~\ref{thm:main} gives a simple solution of the generation
problem in every finitely generated normal subgroup of \(F\)
(Section~\ref{sec:generation}).  It also implies that every weakly
maximal subgroup of \(F\) which is not normal in \(F\) is closed
(Section~\ref{sec:relative}); here a subgroup is \emph{weakly maximal}
if it has infinite index and is maximal among the subgroups of infinite
index.  It follows that every finitely generated subgroup of this kind
is undistorted in \(F\) \cite{GPSclosed}.

Theorem~\ref{thm:main} is also a main ingredient in a forthcoming
paper of the author \cite{relative}, which solves the generation
problem in the finitely generated maximal subgroups of \(F\).  Let
\(M\) be a maximal subgroup of infinite index in \(F\), and let \(M'\)
be the derived subgroup of \(M\).  In \cite{relative} we prove that a
subgroup \(K\) of \(M\) coincides with \(M\) if and only if
\(\Cl(K)=M\) and \(KM'=M\).  We also give in \cite{relative} an
algorithm which decides whether a given finite subset of \(F\)
generates a maximal subgroup of \(F\).

\subsection*{Acknowledgments}
The author was partially supported by the Israel Science Foundation
(grant No.~2275/24).  The proof of Theorem~\ref{thm:main} originates in
the author's notes, which contained a proof of the theorem except in
one case.  In the notation of Lemma~\ref{lem:G}, this case corresponds
to \(\alpha\equiv1\pmod d\).  It was settled by GPT-5.6 (OpenAI).
Later, the author revised the whole proof in conversations with
GPT-6.3 Astra (OpenAI) and Claude Fable 5.2 (Anthropic).  In particular, GPT-6.3 Astra found the reference to
McDermott's lemma \cite[Lemma~3.6]{McD}, which greatly simplified the
proof.  Drafts of the paper were written by GPT-6.3 Astra and Claude
Fable 5.2 and substantially revised by the author.

\section{Preliminaries}
\label{sec:prelim}

\subsection{Thompson's group \texorpdfstring{\(F\)}{F} and tree diagrams}
\label{sec:tree-diagrams}

Recall that Thompson's group \(F\) is the group of all increasing
piecewise linear homeomorphisms of the interval \([0,1]\) with
finitely many breakpoints, where all breakpoints are dyadic fractions
(i.e., elements of the set \(\D=\Z[\frac12]\cap(0,1)\)) and all slopes
are integer powers of \(2\).  The composition in \(F\) is from left to
right; that is, \((fg)(x)=g(f(x))\).

Elements of \(F\) can be represented by pairs of finite binary trees.
In a finite binary tree, every vertex is either a leaf or has two
children, a left child and a right child.  We label every left edge by
\(0\) and every right edge by \(1\).  Thus every path from the root to
a vertex is labelled by a finite binary word, and we do not
distinguish between the path, its label and its terminal vertex.  A
\emph{branch} of the tree is a path from the root to a leaf.  For a
finite binary word \(u\), let \([u]\) denote the \emph{standard dyadic
interval} \([{.}u,\,{.}u1^{\N}]\), that is, the set of all numbers in
\([0,1]\) which have a binary expansion starting with \(u\).  If
\(u_1,\dots,u_n\) are the branches of a finite binary tree, ordered
from left to right, then the intervals \([u_1],\dots,[u_n]\) form a
subdivision of \([0,1]\).

A \emph{tree diagram} is a pair \((T_+,T_-)\) of finite binary trees
with the same number of leaves.  Let \(u_1,\dots,u_n\) be the branches
of \(T_+\) and let \(v_1,\dots,v_n\) be the branches of \(T_-\),
ordered from left to right.  The tree diagram represents the function
\(f\in F\) which maps each interval \([u_i]\) linearly onto \([v_i]\);
that is, \(f\) takes \({.}u_i\omega\) to \({.}v_i\omega\) for every
\(i\) and every infinite binary word \(\omega\).  We say that the tree
diagram has the \emph{pairs of branches} \(u_i\to v_i\),
\(i=1,\dots,n\).

A \emph{caret} is a vertex together with its two children.  Attaching
a caret to the \(i\)th leaf of \(T_+\) and to the \(i\)th leaf of
\(T_-\) does not change the function represented by the tree diagram.
A tree diagram is \emph{reduced} if it cannot be obtained from another
tree diagram in this way.  Every element of \(F\) is represented by a
unique reduced tree diagram \cite{CFP}.

Below, when we say that a function \(f\in F\) has the pair of branches
\(u\to v\), we mean that some tree diagram of \(f\) has this pair of
branches; equivalently, \(f\) maps \([u]\) linearly onto \([v]\).  In
that case, \(f\) has the pair of branches \(uw\to vw\) for every
finite binary word \(w\), and if \(g\in F\) has the pair of branches
\(v\to w\), then \(fg\) has the pair of branches \(u\to w\).

We will be interested in pairs of consecutive branches.  Let \(u_1\)
and \(u_2\) be consecutive branches of a finite binary tree and let
\(u\) be their longest common prefix.  Then
\begin{equation}\label{eq:consecutive}
  u_1\equiv u01^{s}\quad\text{and}\quad u_2\equiv u10^{t}
  \qquad\text{for some }s,t\geq0,
\end{equation}
where \(\equiv\) denotes letter-by-letter equality of words.
The intervals \([u_1]\) and \([u_2]\) meet at the point
\({.}u01^{\N}={.}u10^{\N}\), which is the midpoint of \([u]\).

\subsection{The closure of a subgroup}
\label{sec:core}

Let \(H\) be a subgroup of \(F\).  A function \(f\colon[0,1]\to[0,1]\)
is a \emph{piecewise-\(H\) function} if there is a finite subdivision
of \([0,1]\) such that on each interval of the subdivision \(f\)
coincides with some function in \(H\).  The \emph{closure} of \(H\),
denoted \(\Cl(H)\), is the subgroup of \(F\) of all piecewise-\(H\)
functions which belong to \(F\).  Since all breakpoints of functions
in \(F\) are dyadic fractions, a piecewise-\(H\) function belongs to
\(F\) if and only if there is a dyadic subdivision of \([0,1]\), that
is, a finite subdivision into standard dyadic intervals, such that on
each interval of the subdivision it coincides with some function in
\(H\).  Equivalently, a function \(f\in F\) belongs to \(\Cl(H)\) if
and only if it has a (not necessarily reduced) tree diagram such that
each of its pairs of branches is a pair of branches of some function
in \(H\).  The subgroup \(H\) is \emph{closed} if \(H=\Cl(H)\).  Note
that \(\Cl(\Cl(H))=\Cl(H)\), so the closure of \(H\) is closed, and
that \(H\) and \(\Cl(H)\) have the same orbits in \([0,1]\).

The closure was originally defined in a different way, by means of the
\emph{core} of \(H\).  The construction of the core of a subgroup of a
diagram group is due to Guba and Sapir (1999), but first appeared in
print in \cite{GS}.  We recall the construction for subgroups of \(F\)
in terms of tree diagrams, following
\cite[Definition~2.15]{maximal}; a detailed example can be found in
\cite[Example~2.16]{maximal}.  The core will only be used in
Section~\ref{sec:applications}; it is not used in the proof of
Theorem~\ref{thm:main}.

Take the reduced tree diagrams of the elements of a generating set of
\(H\), and direct the edges of all the trees away from the roots.
Identify all the roots to a single vertex, and in each tree diagram
\((T_+,T_-)\) identify the \(i\)th leaf of \(T_+\) with the \(i\)th
leaf of \(T_-\), for every \(i\).  Then apply foldings of the
following two types.
\begin{enumerate}[label=\textup{(\arabic*)}]
\item If two edges with the same label have the same initial vertex,
  identify the two edges and their terminal vertices.  Repeat as long
  as this is applicable (possibly infinitely many times).  After that,
  every vertex has either no outgoing edges or two outgoing edges, one
  labelled \(0\), which leads to its left child, and one labelled
  \(1\), which leads to its right child.
\item If two distinct vertices have the same left child and the same
  right child, identify the two vertices, their left outgoing edges
  and their right outgoing edges.  Repeat as long as this is
  applicable (possibly infinitely many times).
\end{enumerate}
The resulting directed labelled graph is the \emph{core} of \(H\),
denoted \(\core(H)\), and the vertex obtained from the roots is its
\emph{root}.  The core does not depend on the choice of the generating
set nor on the order in which the foldings are applied \cite{GS}.  If
\(H\) is finitely generated then its core is finite.

A finite binary word \(u\) labels at most one path in \(\core(H)\)
which starts at the root; if there is such a path, we denote its
terminal vertex by \(u^+\).  A function \(f\in F\) is \emph{accepted}
by \(\core(H)\) if for every pair of branches \(u\to v\) of the
reduced tree diagram of \(f\), the words \(u\) and \(v\) label paths
in \(\core(H)\) and \(u^+=v^+\).  The closure of \(H\) is the subgroup
of all functions in \(F\) accepted by \(\core(H)\)
\cite[Theorem~5.6]{generation}.  Moreover, if \(u\) and \(v\) label
paths in \(\core(H)\), then \(u^+=v^+\) if and only if some function
in \(\Cl(H)\) has the pair of branches \(u\to v\)
\cite[Lemma~2.19]{maximal}.

\subsection{The derived subgroup of \texorpdfstring{\(F\)}{F}}
\label{sec:derived}

We recall some facts about the derived subgroup of \(F\), denoted
\(F'\); see \cite{CFP}.  The derived subgroup is the subgroup of all
functions in \(F\) with slope \(1\) both at \(0^+\) and at \(1^-\).
The abelianization of \(F\) is isomorphic to \(\Z^2\), and the
abelianization map \(\ab\colon F\to\Z^2\) sends \(f\in F\) to
\((\log_2 f'(0^+),\log_2 f'(1^-))\).  Thus there is a one-to-one
correspondence between the subgroups of \(F\) which contain \(F'\) and
the subgroups of \(\Z^2\).  Every nontrivial normal subgroup of \(F\)
contains \(F'\).  In particular, every subgroup of finite index in
\(F\) contains \(F'\).  The nontrivial normal subgroups of \(F\) which
are closed are precisely the preimages under \(\ab\) of the subgroups
\(p\Z\times q\Z\) of \(\Z^2\), for integers \(p,q\geq0\)
\cite[Lemma~2.27]{maximal}.

\subsection{Subgroups whose closure contains the derived subgroup}
\label{sec:big}

Let \(H\) be a subgroup of \(F\) such that \(F'\leq\Cl(H)\).  Since
\(F'\) acts transitively on \(\D\), and \(H\) has the same orbits as
\(\Cl(H)\), the subgroup \(H\) acts transitively on \(\D\).  We will
need two further properties of such subgroups.

\begin{lemma}[{\cite[Corollary~2.30]{maximal}}]\label{lem:sigma}
Let \(H\) be a subgroup of \(F\) such that \(F'\leq\Cl(H)\).  Then
there is a finite binary word \(u\) which contains both digits \(0\)
and \(1\) such that for every finite binary word \(w\) there is a
function in \(H\) with the pair of branches \(u\to uw\).
\end{lemma}

Recall that an open interval \((a,b)\) is an \emph{orbital} of a
subgroup \(G\) of \(F\) if \(G\) fixes \(a\) and \(b\) and does not
fix any point in \((a,b)\).  In that case, for all \(x,y\in(a,b)\)
there is a function \(g\in G\) such that \(g(x)>y\).  Indeed, the
supremum of the orbit of \(x\) is fixed by \(G\), and hence it is
equal to \(b\).  The following is a slight variation of
\cite[Lemma~7.9]{generation} and follows immediately from its proof.

\begin{lemma}\label{lem:orbital}
Let \(H\) be a subgroup of \(F\) such that \(F'\leq\Cl(H)\), and let
\(a\in\D\).  Then \((0,a)\) is an orbital of the subgroup of \(H\) of
all functions which fix the interval \([a,1]\) pointwise.
\end{lemma}

Recall that by Theorem~\ref{thm:criterion}, a subgroup \(H\) of \(F\)
such that \(F'\leq\Cl(H)\) contains \(F'\) if and only if there is a
function \(h\in H\) which fixes a dyadic fraction \(c\in\D\) such that
\(h'(c^-)=1\) and \(h'(c^+)=2\).  To prove the existence of such a
function, we will consider the slopes of all the functions in \(H\) at
the dyadic fractions which they fix.

\begin{definition}[{\cite[Definition~8.3]{generation}}]\label{def:SH}
Let \(H\) be a subgroup of \(F\).  We let
\[
  S_H=\bigl\{(r,s)\in\Z^2 \bigm| \exists h\in H\ \exists c\in\D\colon\
  h(c)=c,\ h'(c^-)=2^r,\ h'(c^+)=2^s\bigr\}.
\]
That is, \(S_H\) is the set of all pairs \((r,s)\in\Z^2\) for which
there is a function in \(H\) which fixes some dyadic fraction
\(c\in\D\) and has slope \(2^r\) at \(c^-\) and slope \(2^s\) at
\(c^+\).
\end{definition}

Thus Condition~(2) of Theorem~\ref{thm:criterion} holds if and only if
\((0,1)\in S_H\).  If \(H\) acts transitively on \(\D\), and in
particular if \(F'\leq\Cl(H)\), then \(S_H\) is a subgroup of \(\Z^2\)
\cite[Lemma~3.3]{maximal}.  Indeed, fix \(c\in\D\).  If \(h\in H\)
fixes a dyadic fraction \(b\in\D\) and \(g\in H\) maps \(b\) to \(c\),
then \(g^{-1}hg\) fixes \(c\), and its slopes at \(c^-\) and at
\(c^+\) coincide with the slopes of \(h\) at \(b^-\) and at \(b^+\).
Hence in the definition of \(S_H\) one can consider only the functions
in \(H\) which fix \(c\), and these functions form a subgroup of \(H\).

By \eqref{eq:consecutive}, every two consecutive pairs of branches of
a tree diagram are of the form considered in the following lemma,
which we will use to find elements of \(S_H\).

\begin{lemma}[{\cite[Lemma~3.6]{maximal}}]\label{lem:slopes}
Let \(H\) be a subgroup of \(F\) and let \(f\in H\) be a function with
the pairs of branches
\[
  v01^{s}\to v'01^{s'}\quad\text{and}\quad v10^{t}\to v'10^{t'}.
\]
If there is a function in \(H\) with the pair of branches \(v\to v'\),
then \((s-s',t-t')\in S_H\).
\end{lemma}

\begin{proof}
Let \(g\in H\) be a function with the pair of branches \(v\to v'\).
Then \(fg^{-1}\in H\) has the pairs of branches
\(v01^{s}\to v01^{s'}\) and \(v10^{t}\to v10^{t'}\).  Hence it fixes
the dyadic fraction \({.}v01^{\N}={.}v10^{\N}\), its slope on the left
of this fraction is \(2^{s-s'}\) and its slope on the right is
\(2^{t-t'}\).
\end{proof}

\section{Proof of Theorem~\ref{thm:main}}
\label{sec:main}

Let \(H\) be a subgroup of \(F\) such that \(\Cl(H)\) contains \(F'\).
We have to prove that \(H\) contains \(F'\).  By
Theorem~\ref{thm:criterion}, it suffices to prove that
\((0,1)\in S_H\).

By Lemma~\ref{lem:sigma}, there is a finite binary word \(u\) which
contains both digits \(0\) and \(1\) such that for every finite binary
word \(w\) there is a function in \(H\) with the pair of branches
\(u\to uw\).  We fix such a word \(u\).  Note that
\begin{equation}\label{eq:rich}
\begin{minipage}{0.86\textwidth}
for all finite binary words \(w,w'\) there is a function in \(H\) with
the pair of branches \(uw\to uw'\).
\end{minipage}
\end{equation}
Let \(f_0\) and \(f_1\) be functions in \(H\) with the pairs of
branches \(u\to u0\) and \(u\to u1\), respectively, and let
\(h=f_1^{-1}f_0f_1\).

\begin{lemma}\label{lem:alpha}
The function \(h\) has the pair of branches \(u1\to u10\).  In
particular, \(h\) fixes the dyadic fraction \({.}u1\) and its slope on
the right of \({.}u1\) is \(\frac12\).
\end{lemma}

\begin{proof}
The function \(f_1^{-1}\) has the pair of branches \(u1\to u\), the
function \(f_0\) has the pair of branches \(u\to u0\), and \(f_1\) has
the pair of branches \(u0\to u10\).
\end{proof}

Let \(\alpha\in\Z\) be such that the slope of \(h\) on the left of
\({.}u1\) is \(2^{\alpha}\).  By Lemma~\ref{lem:alpha},
\((\alpha,-1)\in S_H\).  Let \(A\) be the subgroup of \(\Z\) of all
integers \(r\) such that \((r,0)\in S_H\).  It suffices to prove that
\(\alpha\in A\).  Indeed, in that case
\((0,1)=(\alpha,0)-(\alpha,-1)\in S_H\), as required.

For that, we will consider a function in \(H\) which maps the interval
\([u]\) onto its left half \([u0]\) and fixes pointwise a right
neighbourhood of \({.}u\), the left endpoint of \([u]\).

\begin{lemma}\label{lem:k}
There is a function \(k\in H\) which maps \([u]\) onto \([u0]\) and
fixes pointwise a right neighbourhood of \({.}u\).
\end{lemma}

\begin{proof}
Consider the commutator
\[
  k_0=f_0f_1^{-1}f_0^{-1}f_1=f_0h^{-1}.
\]
The function \(f_0\) maps the right endpoint \({.}u1^{\N}\) of \([u]\)
to the right endpoint \({.}u01^{\N}={.}u1\) of \([u0]\), and by
Lemma~\ref{lem:alpha}, \(h\) fixes \({.}u1\).  Hence \(k_0\) maps the
right endpoint of \([u]\) to the right endpoint of \([u0]\).  In
addition, since \(k_0\) is a commutator, it belongs to \(F'\), and
hence it fixes pointwise a right neighbourhood of \(0\).  We will
conjugate \(k_0\) to make this neighbourhood contain \({.}u\).

Let \(e\in(0,{.}u)\) be such that \(k_0\) fixes the interval \([0,e]\)
pointwise.  By Lemma~\ref{lem:orbital}, applied to the dyadic fraction
\({.}u1\), there is a function \(g\in H\) which fixes the interval
\([{.}u1,1]\) pointwise such that \(g(e)>{.}u\).  Let \(k=g^{-1}k_0g\).  Since \(k_0\) fixes the interval
\([0,e]\) pointwise, \(k\) fixes the interval \([0,g(e)]\) pointwise.
In particular, it fixes \({.}u\) and a right neighbourhood of
\({.}u\).  Since \(g\) is the identity on the interval \([{.}u1,1]\)
and \(k_0\) maps \({.}u1^{\N}\) to \({.}u1\), the function \(k\) also
maps \({.}u1^{\N}\) to \({.}u1\).  Hence \(k\) maps
\([u]=[{.}u,{.}u1^{\N}]\) onto \([{.}u,{.}u1]=[u0]\).
\end{proof}

Let \(k\) be a function as in Lemma~\ref{lem:k} and let
\((T_+,T_-)\) be a tree diagram of \(k\).  By attaching carets if
necessary, we can assume that \(u\) is a vertex of \(T_+\).  Let
\(up_1,\dots,up_n\) be the branches of \(T_+\) which have \(u\) as a
prefix, ordered from left to right.  Then \(p_1,\dots,p_n\) are the
branches of a finite binary tree.  Since \(k\) fixes pointwise a right
neighbourhood of \({.}u\), we can also assume that the branch \(up_1\)
is long enough so that \(k\) fixes the interval \([up_1]\) pointwise.
Since \(k\) maps \([u]\) onto \([u0]\), the corresponding branches of
\(T_-\) are of the form \(u0q_1,\dots,u0q_n\), where
\(q_1,\dots,q_n\) are the branches of a finite binary tree.  Thus
\(k\) has the consecutive pairs of branches
\[
  up_i\to u0q_i,\qquad i=1,\dots,n,
\]
and since \(k\) fixes \([up_1]\) pointwise, \(p_1\equiv0q_1\).

Let \(1\leq i<n\).  By \eqref{eq:consecutive}, there are finite binary
words \(w_i,w_i'\) and integers \(s_i,t_i,s_i',t_i'\geq0\) such that
\begin{equation}\label{eq:adjacent}
  p_i\equiv w_i01^{s_i},\quad p_{i+1}\equiv w_i10^{t_i}
  \qquad\text{and}\qquad
  q_i\equiv w_i'01^{s_i'},\quad q_{i+1}\equiv w_i'10^{t_i'}.
\end{equation}
Hence \(k\) has the pairs of branches
\(uw_i01^{s_i}\to u0w_i'01^{s_i'}\) and
\(uw_i10^{t_i}\to u0w_i'10^{t_i'}\).  By \eqref{eq:rich}, there is a
function in \(H\) with the pair of branches \(uw_i\to u0w_i'\).
Hence, by Lemma~\ref{lem:slopes},
\((s_i-s_i',\,t_i-t_i')\in S_H\).  Since \((\alpha,-1)\in S_H\), we
get that
\[
  (s_i-s_i',\,t_i-t_i')+(t_i-t_i')(\alpha,-1)
  =\bigl((s_i+\alpha t_i)-(s_i'+\alpha t_i'),\,0\bigr)\in S_H;
\]
that is,
\begin{equation}\label{eq:corrections}
  (s_i+\alpha t_i)-(s_i'+\alpha t_i')\in A
  \qquad\text{for every }1\leq i<n.
\end{equation}

For a finite binary word \(v\), let \(|v|_0\) and \(|v|_1\) be the
numbers of digits \(0\) and \(1\) in \(v\), respectively, and let
\[
  \lambda_\alpha(v)=\alpha|v|_0-|v|_1.
\]
Note that if \(v_1\equiv w01^{s}\) and \(v_2\equiv w10^{t}\) are
consecutive branches of a finite binary tree, as in
\eqref{eq:consecutive}, then
\begin{equation}\label{eq:lambda-diff}
  \lambda_\alpha(v_2)-\lambda_\alpha(v_1)
  =\bigl(\lambda_\alpha(w)-1+\alpha t\bigr)
   -\bigl(\lambda_\alpha(w)+\alpha-s\bigr)
  =(s+\alpha t)-(1+\alpha).
\end{equation}

\begin{lemma}\label{lem:A}
For every \(i=1,\dots,n\), we have
\(\lambda_\alpha(p_i)-\lambda_\alpha(0q_i)\in A\).
\end{lemma}

\begin{proof}
For \(i=1\) the lemma holds since \(p_1\equiv0q_1\).  Hence, by
induction, it suffices to prove that for every \(1\leq i<n\),
\[
  \bigl(\lambda_\alpha(p_{i+1})-\lambda_\alpha(0q_{i+1})\bigr)
  -\bigl(\lambda_\alpha(p_i)-\lambda_\alpha(0q_i)\bigr)\in A.
\]
Rearranging the terms and using \eqref{eq:adjacent} and
\eqref{eq:lambda-diff}, we get that this integer is equal to
\[
  \bigl(\lambda_\alpha(p_{i+1})-\lambda_\alpha(p_i)\bigr)
  -\bigl(\lambda_\alpha(q_{i+1})-\lambda_\alpha(q_i)\bigr)
  =(s_i+\alpha t_i)-(s_i'+\alpha t_i'),
\]
which belongs to \(A\) by \eqref{eq:corrections}.
\end{proof}

To complete the proof we need the following lemma about finite binary
trees, which will be proved in Section~\ref{sec:trees}.

\begin{lemma}\label{lem:trees}
Let \(\alpha\) be an integer, and let \(p_1,\dots,p_n\) and
\(q_1,\dots,q_n\) be the branches of two finite binary trees with the
same number of leaves, ordered from left to right.  Then \(\alpha\)
belongs to the subgroup of \(\Z\) generated by the integers
\(\lambda_\alpha(p_i)-\lambda_\alpha(0q_i)\), \(i=1,\dots,n\).
\end{lemma}

Lemma~\ref{lem:trees} enables us to finish the proof.  Indeed, by
Lemmas~\ref{lem:A} and~\ref{lem:trees}, \(\alpha\in A\).  That
completes the proof of Theorem~\ref{thm:main}.

\section{The two binary trees}\label{sec:trees}

In this section we prove Lemma~\ref{lem:trees}.  Let \(\alpha\) be an
integer, and let \(p_1,\dots,p_n\) and \(q_1,\dots,q_n\) be the
branches of two finite binary trees \(T\) and \(T'\) with the same
number of leaves, ordered from left to right.  We have to prove that
\(\alpha\) belongs to the subgroup of \(\Z\) generated by the integers
\(\lambda_\alpha(p_i)-\lambda_\alpha(0q_i)\), \(i=1,\dots,n\).  This
subgroup is generated by the greatest common divisor \(d\) of these
integers, so we have to prove that \(d\) divides \(\alpha\).  If
\(\alpha=0\), there is nothing to prove, so we assume that
\(\alpha\neq0\).

We note first that \(d\neq0\); that is, these integers are not all
zero.  Indeed, the intervals \([p_1],\dots,[p_n]\) cover \([0,1]\),
whereas the intervals \([0q_1],\dots,[0q_n]\) cover only
\([0,\frac12]\).  Hence there is a smallest index \(i\) such that
\(p_i\not\equiv0q_i\).  By the minimality of \(i\), the intervals
\([p_i]\) and \([0q_i]\) have the same left endpoint.  Hence one of the
words \(p_i\) and \(0q_i\) is obtained from the other by adding
\(m\geq1\) digits \(0\) at its end, and so
\(\lambda_\alpha(p_i)-\lambda_\alpha(0q_i)=\pm m\alpha\neq0\).

If \(d=1\), we are done.  Hence we can assume that \(d\geq2\).  Note
that
\begin{equation}\label{eq:mod}
  \lambda_\alpha(p_i)\equiv\lambda_\alpha(0q_i)\pmod d
  \qquad\text{for every } i=1,\dots,n.
\end{equation}
Recall that \(\lambda_\alpha(v)=\alpha|v|_0-|v|_1\) for every finite
binary word \(v\).  Hence for every finite binary word \(v\),
\begin{equation}\label{eq:children}
  \lambda_\alpha(v0)=\lambda_\alpha(v)+\alpha
  \qquad\text{and}\qquad
  \lambda_\alpha(v1)=\lambda_\alpha(v)-1.
\end{equation}

We label the vertices of the two trees by elements of \(\Z/d\Z\): every
vertex \(v\) of \(T\) is labelled by \(\lambda_\alpha(v)\) modulo
\(d\), and every vertex \(v\) of \(T'\) is labelled by
\(\lambda_\alpha(0v)\) modulo \(d\).  Then the following hold.
\begin{enumerate}[label=(\arabic*)]
\item The root of \(T\) is labelled by \(0\) and the root of \(T'\) is
  labelled by \(\alpha\).
\item By \eqref{eq:mod}, for every \(i\), the \(i\)th leaf of \(T\) and
  the \(i\)th leaf of \(T'\) have the same label.
\item By \eqref{eq:children}, in both trees, if a vertex which is not a
  leaf is labelled by \(j\), then its left child is labelled by
  \(j+\alpha\) and its right child is labelled by \(j-1\).
\end{enumerate}

Consider the group
\[
  G_{d,\alpha}=\bigl\langle\, x_j\ (j\in\Z/d\Z)\ \bigm|\
  x_j=x_{j+\alpha}x_{j-1}\ (j\in\Z/d\Z)\,\bigr\rangle.
\]
We replace every label \(j\) in the two trees by the generator \(x_j\)
of \(G_{d,\alpha}\).  Then, by (3) and the defining relations of
\(G_{d,\alpha}\), in both trees the label of every vertex which is not
a leaf is equal in \(G_{d,\alpha}\) to the product of the label of its
left child and the label of its right child.  Hence in both trees the
label of the root is equal in \(G_{d,\alpha}\) to the product of the
labels of the leaves, ordered from left to right.  By (2), the two
products coincide.  Hence, by (1), \(x_0=x_\alpha\) in
\(G_{d,\alpha}\).  Since \(x_0=x_\alpha x_{-1}\) is one of the defining
relations, \(x_{-1}=1\) in \(G_{d,\alpha}\).  The map
\(x_j\mapsto x_{j+1}\) permutes the defining relations of
\(G_{d,\alpha}\), and hence it extends to an automorphism of
\(G_{d,\alpha}\).  Therefore \(x_j=1\) for every \(j\); that is,
\(G_{d,\alpha}\) is trivial.  Thus the following lemma completes the
proof of Lemma~\ref{lem:trees}.

\begin{lemma}\label{lem:G}
Let \(d\geq2\) and let \(\alpha\) be an integer.  If the group
\(G_{d,\alpha}\) is trivial, then \(d\) divides \(\alpha\).
\end{lemma}

The groups \(G_{d,\alpha}\) belong to a well-studied family of groups,
the groups of Fibonacci type (see the survey \cite{Wil}); these are
the groups
\[
  G_n(m,k)=\bigl\langle\, x_i\ (i\in\Z/n\Z)\ \bigm|\
  x_{i+k}=x_ix_{i+m}\ (i\in\Z/n\Z)\,\bigr\rangle.
\]
Indeed, \(G_{d,\alpha}=G_d(-\alpha-1,-\alpha)\).
Lemma~\ref{lem:G} follows from \cite[Lemma~3.6]{McD}, by which
\(G_n(m,k)\) is trivial if and only if \(m\equiv k\) or
\(k\equiv0\pmod n\).  In the proof of that lemma, the nontriviality
of the groups is not proved directly; it is deduced from earlier
results on the groups of Fibonacci type (see \cite{Wil}).  For the
convenience of the reader, we give a short self-contained proof of
Lemma~\ref{lem:G}.

\begin{proof}[Proof of Lemma~\ref{lem:G}]
Assume that \(G_{d,\alpha}\) is trivial, and assume by contradiction
that \(d\) does not divide \(\alpha\).  We first consider the
abelianization of \(G_{d,\alpha}\) and prove that
\(\alpha\equiv1\pmod d\).

Let \(e_j\), \(j\in\Z/d\Z\), be the standard basis of \(\Z^d\).  For a
vector \(v\in\Z^d\), we call the coefficient of \(e_j\) in \(v\) the
\emph{coordinate \(j\)} of \(v\).  Let
\(v_j=e_j-e_{j+\alpha}-e_{j-1}\).  The abelianization of
\(G_{d,\alpha}\) is the quotient of \(\Z^d\) by the subgroup generated
by the vectors \(v_j\).  Since the abelianization is trivial, the
vectors \(v_j\) generate \(\Z^d\).  In particular,
\(e_0\) is an integer combination of the vectors \(v_j\):
\begin{equation}\label{eq:e0}
  e_0=\sum_jn_jv_j\qquad\text{for some integers } n_j.
\end{equation}
The linear map \(\rho\) of \(\Z^d\) given by \(\rho(e_j)=e_{j+1}\)
preserves the standard inner product and maps \(v_j\) to \(v_{j+1}\)
for every \(j\).  It follows that the inner products of the vectors
\(v_j\) do not change when every \(v_j\) is replaced by \(v_{-j}\);
that is, for all \(i,j\),
\begin{equation}\label{eq:gram}
  \ip{v_i}{v_j}=\ip{v_{-i}}{v_{-j}}.
\end{equation}
Indeed, \(\rho^{-i-j}\) maps \(v_i\) to \(v_{-j}\) and \(v_j\) to
\(v_{-i}\).  Hence \(\ip{v_i}{v_j}=\ip{v_{-j}}{v_{-i}}\), which is
equal to \(\ip{v_{-i}}{v_{-j}}\) by the symmetry of the inner product.

We replace every \(v_j\) in \eqref{eq:e0} by \(v_{-j}\) and consider
the vector \(w=\sum_jn_jv_{-j}\).  By \eqref{eq:gram},
\[
  \ip{w}{w}=\sum_{i,j}n_in_j\ip{v_{-i}}{v_{-j}}
  =\sum_{i,j}n_in_j\ip{v_i}{v_j}=\ip{e_0}{e_0}=1,
\]
and in the same way,
\begin{equation}\label{eq:mirror}
  \ip{w}{v_{-j}}=\ip{e_0}{v_j}\qquad\text{for every } j.
\end{equation}

We claim that \(w=e_0\).  Indeed, \(w\) is an integer vector and
\(\ip{w}{w}=1\), so \(w=\pm e_k\) for some \(k\).  The sum of the
coordinates of each vector \(v_j\) is \(-1\).  Hence the sum of the
coordinates of \(w\) is \(-\sum_jn_j\), and by \eqref{eq:e0} this is
also the sum of the coordinates of \(e_0\), which is \(1\).  Hence
\(w=e_k\).  Since \(d\geq2\) and \(d\) does not divide \(\alpha\), we
have \(-1\not\equiv0\) and \(\alpha\not\equiv0\pmod d\).  Hence the
coordinate \(0\) of \(v_0=e_0-e_\alpha-e_{-1}\) is \(1\), and all its
other coordinates are not positive.  By \eqref{eq:mirror} for \(j=0\),
the coordinate \(k\) of \(v_0\) is \(\ip{e_k}{v_0}=\ip{e_0}{v_0}=1\).
Hence \(k=0\).

Thus, by \eqref{eq:mirror} for \(j=1\), we have
\(\ip{e_0}{v_{-1}}=\ip{e_0}{v_1}\); that is, the vectors \(v_{-1}\) and
\(v_1\) have the same coordinate \(0\).  The coordinate \(0\) of
\(v_1=e_1-e_{1+\alpha}-e_0\) is negative.  Hence the coordinate \(0\)
of \(v_{-1}=e_{-1}-e_{\alpha-1}-e_{-2}\) is negative, so
\(\alpha-1\equiv0\) or \(-2\equiv0\pmod d\).  In the latter case
\(d=2\), and \(\alpha\equiv1\pmod d\) since \(d\) does not divide
\(\alpha\).  Thus \(\alpha\equiv1\pmod d\).

Hence the defining relations of \(G_{d,\alpha}\) are
\(x_j=x_{j+1}x_{j-1}\).  To get a contradiction, it suffices to find
a group with nontrivial elements \(X_j\), \(j\in\Z/d\Z\), such that
\(X_j=X_{j+1}X_{j-1}\) for every \(j\).  We look for elements of the
form \(X_j=A^{-j}X_0A^{j}\), where \(A^d=1\).  Then conjugation by
\(A\) shifts the indices, so it suffices to have \(X_0=X_1X_{-1}\).  For
\(X_0=A^{-1}B\) we have
\[
  X_1X_{-1}=A^{-2}(BAB)A^{-1},
\]
so the relation \(X_0=X_1X_{-1}\) holds if \(ABA=BAB\).  Accordingly,
let
\[
  A=\mat{1}{-1}{0}{1}\qquad\text{and}\qquad B=\mat{1}{0}{1}{1}
\]
in \(\SL_2(\Z/d\Z)\).  Then \(A^d=I\), \(ABA=BAB\) and
\(A^{-1}B\neq I\).  Hence the elements \(X_j=A^{-j}(A^{-1}B)A^{j}\),
\(j\in\Z/d\Z\), are as required.
\end{proof}

\section{Applications}
\label{sec:applications}

\subsection{Generation of normal subgroups}
\label{sec:generation}

Whether the closure of a subgroup of \(F\) contains \(F'\) can be read
off its core.  Let \(H\) be a subgroup of \(F\).  A vertex of the core
\(\core(H)\) is a \emph{middle vertex} if it is of the form \(u^+\) for
some finite binary word \(u\) which contains both digits \(0\) and
\(1\).  By \cite[Lemma~7.1]{generation} (see also
\cite[Lemma~2.28]{maximal}), the closure \(\Cl(H)\) contains \(F'\) if
and only if \(\core(H)\) has a unique middle vertex and this vertex has
two outgoing edges.  Hence Theorem~\ref{thm:main} implies the
following.

\begin{corollary}\label{cor:generation}
Let \(H\) be a subgroup of \(F\).  Then \(H\) contains \(F'\) if and
only if the core \(\core(H)\) has a unique middle vertex and this
vertex has two outgoing edges.
\end{corollary}

Recall that the nontrivial normal subgroups of \(F\) are the subgroups
which contain \(F'\), and that such a subgroup is determined by its
image under \(\ab\) (Section~\ref{sec:derived}).  Hence
Corollary~\ref{cor:generation} solves the generation problem in every
nontrivial normal subgroup \(N\) of \(F\): a subset \(X\) of \(F\)
generates \(N\) if and only if the core of the subgroup generated by
\(X\) satisfies the condition of Corollary~\ref{cor:generation} and
\(\ab(X)\) generates \(\ab(N)\).  For \(N=F\) this is
\cite[Corollary~3.13]{maximal}.

\begin{example}\label{ex:normal}
Let \(x_0\) and \(y\) be the functions in \(F\) with the following
pairs of branches.
\[
  x_0\colon\ \left\{
  \begin{aligned}
    00&\to0\\ 01&\to10\\ 1&\to11
  \end{aligned}\right.
  \qquad\qquad
  y\colon\ \left\{
  \begin{aligned}
    00&\to00\\ 010&\to01\\ 011&\to100\\ 10&\to101\\ 11&\to11
  \end{aligned}\right.
\]
That is, \(y\) is the identity outside \([\frac14,\frac34]\) and acts
on \([\frac14,\frac34]\) as a rescaled copy of \(x_0\).  Let \(H\) be
the subgroup generated by \(x_0\) and \(y\).  The two tree diagrams
above are reduced.  Hence, by the construction of the core, for each
pair of branches \(u\to v\) listed above, the paths labelled by \(u\)
and by \(v\) in \(\core(H)\) end at the same vertex; that is,
\(u^+=v^+\) (Section~\ref{sec:core}).
The pairs of branches of \(x_0\) give \((00)^+=0^+\), \((11)^+=1^+\)
and \((01)^+=(10)^+\).  Hence \((0^i1)^+=(01)^+\) and
\((1^i0)^+=(10)^+\) for every \(i\geq1\), and all these vertices
coincide.  Let \(z\) be this vertex.  The pairs of branches
\(010\to01\) and \(10\to101\) of \(y\) give \((010)^+=(01)^+=z\) and
\((101)^+=(10)^+=z\); that is, \(z\) has two outgoing edges, and both
of them end at \(z\).  Hence every finite binary word \(u\) which
contains both digits labels a path in \(\core(H)\) which ends at
\(z\).  Indeed, \(u\) has a prefix of the form \(0^i1\) or \(1^i0\),
the path labelled by this prefix ends at \(z\), and every edge which
leaves \(z\) ends at \(z\).  Thus \(z\) is the unique middle vertex of
\(\core(H)\), and it has two outgoing edges.  Hence, by
Corollary~\ref{cor:generation}, \(H\) contains \(F'\).  Since
\(\ab(x_0)=(1,-1)\) and \(\ab(y)=(0,0)\), it follows that
\(x_0\) and \(y\) generate the normal subgroup
\(\ab^{-1}(\Z(1,-1))\); that is, the subgroup of all \(f\in F\) such
that \(f'(0^+)f'(1^-)=1\).
\end{example}

\subsection{Weakly maximal subgroups}
\label{sec:relative}

By \cite[Theorem~1.1]{maximal}, every maximal subgroup of \(F\)
which has infinite index in \(F\), or equivalently, which is not normal
in \(F\), is closed.  Theorem~\ref{thm:main} enables us to extend this
result.  Recall that a subgroup of a group \(G\) is \emph{weakly
maximal} if it has infinite index in \(G\) and is maximal among the
subgroups of infinite index in \(G\).  In particular, every maximal
subgroup of infinite index is weakly maximal.

A weakly maximal subgroup of \(F\) need not be closed.  Indeed, by the
correspondence between the subgroups of \(F\) which contain \(F'\) and
the subgroups of \(\Z^2\), a normal subgroup \(N\) of \(F\) is weakly
maximal if and only if \(\ab(N)\) is generated by \((a,b)\) for some
coprime integers \(a\) and \(b\).  By Section~\ref{sec:derived}, such a subgroup is closed if
and only if \(\ab(N)\) is \(\Z\times\{0\}\) or \(\{0\}\times\Z\).  For
example, the subgroup \(N=\ab^{-1}(\Z(1,-1))\) from
Example~\ref{ex:normal} is weakly maximal and not closed.  In fact,
its closure is \(F\): the closure of \(N\) is a closed normal subgroup
of \(F\), so its image under \(\ab\) is of the form
\(p\Z\times q\Z\), and this image contains \((1,-1)\).  For
subgroups which are not normal in \(F\), this cannot happen.

\begin{corollary}\label{cor:weak-closed}
Every weakly maximal subgroup of \(F\) which is not normal in \(F\) is
closed.
\end{corollary}

\begin{proof}
Let \(M\) be a weakly maximal subgroup of \(F\) which is not normal in
\(F\).  Then \(M\) does not contain \(F'\), and hence, by
Theorem~\ref{thm:main}, \(\Cl(M)\) does not contain \(F'\).  Since
every subgroup of finite index in \(F\) contains \(F'\), the subgroup
\(\Cl(M)\) has infinite index in \(F\).  Since \(M\leq\Cl(M)\) and
\(M\) is weakly maximal, \(M=\Cl(M)\).
\end{proof}

\bigskip
\noindent
\textsc{Department of Mathematics, Ben-Gurion University of the Negev,
Be'er Sheva, Israel}\\
\textit{Email address:}
\href{mailto:golangi@bgu.ac.il}{\texttt{golangi@bgu.ac.il}}

\end{document}